\documentclass[11pt,a4paper]{article}
\usepackage[margin=26mm]{geometry}
\usepackage{amsmath,amssymb,amsthm,mathtools}
\usepackage[T1]{fontenc}
\usepackage{lmodern}
\usepackage[colorlinks=true,linkcolor=blue,citecolor=blue,urlcolor=blue]{hyperref}
\newtheorem{theorem}{Theorem}[section]
\newtheorem{proposition}[theorem]{Proposition}
\newtheorem{corollary}[theorem]{Corollary}
\theoremstyle{remark}\newtheorem{remark}[theorem]{Remark}
\newcommand{\R}{\mathbb R}

\newcommand{\Sph}{\mathbb S^2}
\newcommand{\sinc}{\operatorname{sinc}}
\newcommand{\norm}[1]{\left\lVert #1\right\rVert}
\newcommand{\abs}[1]{\left|#1\right|}
\numberwithin{equation}{section}
\title{Grand Lebesgue space norm estimates for geometrical operators: the Fourier extension operator on the sphere}
\author{Maria Rosaria Formica$^{1}$, Eugene Ostrovsky$^{2}$ and Leonid Sirota$^{3}$}
\date{}
\begin{document}
\maketitle
\vspace{-1.4em}
\begin{center}\small
$^{1}$ Universit\`a degli Studi di Napoli ``Parthenope'', via Generale Parisi 13,\\ Palazzo Pacanowsky, 80132 Napoli, Italy\\
\texttt{mara.formica@uniparthenope.it}\\[3pt]
$^{2}$ Bar-Ilan University, Department of Mathematics and Statistics,\\ 52900 Ramat Gan, Israel\\
\texttt{eugostrovsky@gmail.com}\\[3pt]
$^{3}$ Sapir Academic College, Israel\\
\texttt{sirota3@bezeqint.net}
\end{center}
\begin{abstract}
We study the passage from Lebesgue space estimates for geometrical operators to Grand Lebesgue space estimates, with particular attention to the Fourier extension operator on the two-dimensional unit sphere. We formulate an extrapolation principle allowing different source and target measure spaces and exponent-dependent admissibility conditions. We establish bounds and asymptotic formulas for a weighted sinc integral that enters the sharp extension constant. Using the sharp Fourier extension inequality of Tang and Xu and its quartic endpoint due to Foschi, we obtain an exact Grand Lebesgue space operator norm for a class of generating functions. We also derive a uniform distribution estimate from the sharp moment bounds and determine the exact leading asymptotic of the largest superlevel-set volume near the maximal possible modulus, using the geometry of the extension kernel.
\end{abstract}

\section{Introduction and notation}
Let $(X,\mathcal B,\mu)$ and $(Y,\mathcal A,\lambda)$ be nonzero $\sigma$-finite measure spaces. For a measurable complex-valued function $f$ on $X$ and $1\le p<\infty$, write
\[
 \norm{f}_{L^p(X,\mu)}=\left(\int_X |f|^p\,d\mu\right)^{1/p}.
\]
The norm for $p=\infty$ is the essential supremum. Functions are identified up to equality almost everywhere.

We consider operators $U$ taking functions on $X$ to functions on $Y$; linearity is not required for the extrapolation argument. A typical situation is that for a parameter $\beta$ associated with the underlying geometry, one has estimates
\begin{equation}\label{eq:Lp}
 \norm{Uf}_{L^r(Y,\lambda)}\le A(q,\beta,r)\nu(r)\norm{f}_{L^q(X,\mu)},
\end{equation}
where $A(q,\beta,r)$ and $\nu(r)$ are positive finite quantities for the admissible pairs $(q,r)$. We use the term geometrical operator descriptively for operators arising from geometrical configurations, such as Fourier extension from a sphere. The source and target need not be the same space.

The passage from ordinary Lebesgue bounds to Grand Lebesgue space bounds is related to the method developed in \cite{OSR, FOS, LOS}; see also \cite{Fiorenza, Tail}. Our aim is to apply that method to the sharp sphere extension inequality and to examine the dependence of its constants on the output exponent. The sharp ordinary Lebesgue inequality is an input, not a result proved in this paper.

\section{Grand Lebesgue spaces and extrapolation}
Let $1\le a<b\le\infty$, and let $\psi:(a,b)\to(0,\infty)$ be measurable and finite, with $\inf_{a<p<b}\psi(p)>0$. The Grand Lebesgue space $G\psi(X)$ consists of measurable functions for which
\begin{equation}\label{eq:GLS}
 \norm{f}_{G\psi(X)}:=\sup_{a<p<b}\frac{\norm{f}_{L^p(X)}}{\psi(p)}<\infty.
\end{equation}
It is a rearrangement-invariant Banach function space in the usual setting of such spaces (see \cite{LOS,FOS}). Completeness follows, in particular, by taking a Cauchy sequence in the norm \eqref{eq:GLS}, passing to its $L^p$ limits for each $p\in(a,b)$, identifying those limits by convergence in measure on sets of finite measure, and using the uniform Cauchy bounds in \eqref{eq:GLS}.

The distribution function of a measurable function $g$ on $Y$ is
\[
 D_g(t)=\lambda\{y\in Y:|g(y)|\ge t\},\qquad t>0.
\]
If $\norm{g}_{G\zeta(Y)}=K>0$, Chebyshev's inequality yields
\begin{equation}\label{eq:tail}
 D_g(t)\le \inf_{c<r<d}\left(\frac{K\zeta(r)}{t}\right)^r
 =\exp\left(-\sup_{c<r<d}r\log\frac{t}{K\zeta(r)}\right),
\end{equation}
where $\zeta$ is the generating function on $(c,d)$ and $\exp(-\infty)=0$. This estimate does not require a probability measure. On probability spaces, for example, $\norm{g}_{L^p}\le C\sqrt p$ for $p\ge1$ implies a subgaussian estimate $D_g(t)\le C_1\exp(-c_1t^2)$ for suitable positive constants $C_1,c_1$. No assertion of a prefactor equal to one for all small $t$ is needed.

For measurable sets of measure $h\in(0,\infty)$, the norm of their indicator equals
\[
 \phi_{G\psi}(h)=\sup_{a<p<b}\frac{h^{1/p}}{\psi(p)},
\]
which gives the fundamental function whenever such measures are realized.

\begin{theorem}[Extrapolation]\label{thm:extrap}
Suppose $U$ is defined on $G\psi(X)$ and \eqref{eq:Lp} holds for every $f\in G\psi(X)$ and every admissible pair $(q,r)$. For $r\in(c,d)$, where $1\le c<d\le\infty$, denote by $Q(r)\subset(a,b)$ the nonempty set of admissible input exponents. Define
\begin{equation}\label{eq:zeta}
 \zeta(r)=\nu(r)\inf_{q\in Q(r)}\bigl(A(q,\beta,r)\psi(q)\bigr).
\end{equation}
Assume that $\zeta$ is measurable and finite on $(c,d)$ and that $\inf_{c<r<d}\zeta(r)>0$. Then
\begin{equation}\label{eq:main}
 \norm{Uf}_{G\zeta(Y)}\le\norm{f}_{G\psi(X)}.
\end{equation}
In addition, for $K=\norm{f}_{G\psi(X)}>0$,
\[
 D_{Uf}(t)\le\inf_{c<r<d}\left(\frac{K\zeta(r)}{t}\right)^r,\qquad t>0.
\]
\end{theorem}
\begin{proof}
For each $q\in Q(r)$, \eqref{eq:GLS} gives $\norm{f}_{L^q}\le K\psi(q)$. Therefore \eqref{eq:Lp} implies $\norm{Uf}_{L^r}\le K A(q,\beta,r)\nu(r)\psi(q)$. Taking the infimum over $q\in Q(r)$ proves $\norm{Uf}_{L^r}\le K\zeta(r)$. Dividing by $\zeta(r)$ and taking the supremum over $r$ gives \eqref{eq:main}. The distribution estimate follows by Chebyshev's inequality. If $K=0$, \eqref{eq:Lp} implies $Uf=0$ almost everywhere.
\end{proof}
\begin{remark}
The generating function $\zeta$ is independent of the individual function $f$. The constant one in \eqref{eq:main} need not be optimal without further assumptions. Section~\ref{sec:sphere} supplies a situation in which it is optimal. The same proof applies to an endpoint input estimate at $q=a$ or $q=b$ if a bound at that exponent is separately available.
\end{remark}

\section{A weighted sinc integral}
Set $\sinc x=\sin x/x$ for $x\ne0$ and $\sinc 0=1$. We study
\begin{equation}\label{eq:A}
 I(q,\beta)=\int_0^\infty |\sinc x|^q x^\beta\,dx,
 \qquad q>0.
\end{equation}
\begin{proposition}\label{prop:bounds}
The integral \eqref{eq:A} is finite exactly when $-1<\beta<q-1$. In this range,
\begin{equation}\label{eq:upper}
 I(q,\beta)\le\frac1{\beta+1}+\frac1{q-\beta-1}
 =\frac{q}{(\beta+1)(q-\beta-1)}.
\end{equation}
If also $q\ge1$, then
\begin{equation}\label{eq:lower}
 I(q,\beta)\ge\frac{5}{6(\beta+1)}q^{-(\beta+1)/2}.
\end{equation}
\end{proposition}
\begin{proof}
Near zero, $\sinc x\to1$, so convergence there is equivalent to $\beta>-1$. For $x\ge1$, $|\sinc x|\le x^{-1}$; this proves convergence at infinity when $q>\beta+1$. Conversely, on each interval $[k\pi+\pi/6,k\pi+5\pi/6]$, $k\ge1$, we have $|\sin x|\ge1/2$ and $x$ is comparable to $k$. The integral at infinity thus dominates a positive constant times $\sum_{k\ge1}k^{\beta-q}$, which diverges if $\beta-q\ge-1$.

Splitting the integral at one gives \eqref{eq:upper}. For $0\le x\le q^{-1/2}\le1$, the Taylor bound $\sinc x\ge1-x^2/6$ implies $|\sinc x|^q\ge(1-1/(6q))^q\ge5/6$ by Bernoulli's inequality. Integrating over this interval proves \eqref{eq:lower}.
\end{proof}

\begin{theorem}[Large-exponent asymptotics]\label{thm:asymp}
For each fixed $\beta>-1$, as $q\to\infty$,
\begin{equation}\label{eq:asymp}
 I(q,\beta)\sim \frac12\,6^{(\beta+1)/2}
 \Gamma\left(\frac{\beta+1}{2}\right)q^{-(\beta+1)/2}.
\end{equation}
\end{theorem}
\begin{proof}
Put $\alpha=(\beta+1)/2>0$. For sufficiently small $\delta>0$, the expansion
\[
 \log(\sinc x)=-x^2/6+O(x^4),\qquad x\to0,
\]
holds on $(0,\delta)$, and $\log(\sinc x)\le-c_0x^2$ there for some $c_0>0$. The substitution $x=u/\sqrt q$ gives
\[
 q^\alpha\int_0^\delta |\sinc x|^q x^\beta\,dx
 =\int_0^{\delta\sqrt q}|\sinc(u/\sqrt q)|^q u^\beta\,du.
\]
The integrand, extended by zero outside its integration interval, converges pointwise for $u>0$ to $e^{-u^2/6}u^\beta$ and is dominated by the integrable function $e^{-c_0u^2}u^\beta$. The limit of the integral is therefore $6^\alpha\Gamma(\alpha)/2$.

On $[\delta,\infty)$ the continuous function $|\sinc x|$ has supremum $\rho<1$, since $|\sin x|<x$ for $x>0$ and $\sinc x\to0$ at infinity. Choose $q_0>\beta+1$. For $q\ge q_0$ the remaining integral is bounded by $\rho^{q-q_0}I(q_0,\beta)$ and is negligible after multiplication by $q^\alpha$. This proves \eqref{eq:asymp}.
\end{proof}

\begin{proposition}[Boundary asymptotics]\label{prop:boundary}
For each fixed $q>0$, define
\[
 m_q=\frac1\pi\int_0^\pi |\sin x|^q\,dx
 =\frac{\Gamma((q+1)/2)}{\sqrt\pi\,\Gamma((q+2)/2)}.
\]
Then
\begin{equation}\label{eq:boundary}
 \lim_{\beta\downarrow-1}(\beta+1)I(q,\beta)=1,
 \qquad
 \lim_{\beta\uparrow q-1}(q-\beta-1)I(q,\beta)=m_q.
\end{equation}
\end{proposition}
\begin{proof}
For the first limit, write $|\sinc x|^q=1+O_q(x^2)$ on $(0,1]$. The integral over $(0,1)$ equals $(\beta+1)^{-1}+O_q(1)$ as $\beta\downarrow-1$, while the integral over $[1,\infty)$ is bounded by $(q-\beta-1)^{-1}$.

For the second limit put $\varepsilon=q-\beta-1>0$. The function $h(x)=|\sin x|^q-m_q$ is periodic of period $\pi$ and mean zero. Its primitive $H(x)=\int_1^x h(u)\,du$ is bounded. Integration by parts gives
\[
 \int_1^\infty h(x)x^{-1-\varepsilon}\,dx
 =(1+\varepsilon)\int_1^\infty H(x)x^{-2-\varepsilon}\,dx=O_q(1).
\]
The mean term integrates to $m_q/\varepsilon$. The integral on $(0,1)$ stays bounded as $\beta\uparrow q-1$. The gamma expression for $m_q$ follows from the beta integral. This proves both limits.
\end{proof}
\begin{remark}
The bound \eqref{eq:upper} gives the correct order at each boundary for fixed $q$, by Proposition~\ref{prop:boundary}. However, no positive absolute constant times its right-hand side is a lower bound throughout the whole admissible region: for fixed $\beta$, the right-hand side tends to $(\beta+1)^{-1}$, whereas $I(q,\beta)\to0$ by Theorem~\ref{thm:asymp}.
\end{remark}

\section{Sharp Grand Lebesgue estimates on the sphere}\label{sec:sphere}
Let $\sigma$ denote the surface area measure on $\Sph$ and let $\mu=\sigma/(4\pi)$ be its probability normalization. On $L^2(\Sph,\mu)$ consider the extension operator
\begin{equation}\label{eq:T}
 Tf(x)=\int_{\Sph}e^{-ix\cdot\omega}f(\omega)\,d\mu(\omega),\qquad x\in\R^3.
\end{equation}
By rotational invariance and integration in spherical coordinates,
\[
 \phi(x):=T1(x)=\frac12\int_{-1}^1e^{-i|x|u}\,du=\sinc |x|.
\]
Consequently, writing $s$ for the output exponent, we have
\begin{equation}\label{eq:C}
 C(s):=\norm{\phi}_{L^s(\R^3)}=(4\pi I(s,2))^{1/s},\qquad s>3.
\end{equation}
The sharp extension inequality of Tang and Xu \cite{Tang} for $s>4$, together with Foschi's result \cite{Foschi} for $s=4$, gives
\begin{equation}\label{eq:sharp}
 \norm{Tf}_{L^s(\R^3)}\le C(s)\norm{f}_{L^2(\Sph,\mu)},\qquad 4\le s<\infty.
\end{equation}
Equality holds for $f=1$. Thus $C(s)$ is the exact operator norm under this normalization. For the unnormalized extension $Ef=\widehat{f\sigma}=4\pi Tf$, one obtains instead
\[
 \norm{E}_{L^2(\Sph,\sigma)\to L^s(\R^3)}=\sqrt{4\pi}\,C(s).
\]
Theorem~\ref{thm:asymp} yields
\begin{equation}\label{eq:Casy}
 C(s)^s=4\pi I(s,2)\sim (6\pi)^{3/2}s^{-3/2},\qquad s\to\infty.
\end{equation}
In particular $C(s)\to1$, and
\[
 \log C(s)=-\frac{3\log s}{2s}+\frac{3\log(6\pi)}{2s}+o(s^{-1}).
\]
By dominated convergence $C$ is continuous and positive on $[4,\infty)$; together with its limit this implies $\inf_{s\ge4} C(s)>0$.

\begin{theorem}[Exact GLS norm for a class of generating functions]\label{thm:sphere}
Suppose $1\le a<b\le\infty$, $b>2$, and $\psi$ is a generating function on $(a,b)$. Let
\[
 m=\inf_{a<p<b}\psi(p),\qquad M=\inf_{\substack{a<p<b\\p\ge2}}\psi(p).
\]
For $s\in(4,\infty)$ put $\zeta(s)=M C(s)$. Then
\begin{equation}\label{eq:boundsnorm}
 \frac{m}{M}\le\norm{T}_{G\psi(\Sph,\mu)\to G\zeta(\R^3)}\le1.
\end{equation}
If $M=m$, the upper bound is an equality; in particular the operator norm equals one. This includes the case $2\in(a,b)$ and $\psi(2)=m$.
\end{theorem}
\begin{proof}
Since $\mu$ is a probability measure, for every $p\ge2$ in $(a,b)$, H\"older's inequality and \eqref{eq:GLS} imply
\[
 \norm{f}_{L^2(\mu)}\le\norm{f}_{L^p(\mu)}\le\psi(p)\norm{f}_{G\psi(\mu)}.
\]
Taking the infimum gives $\norm{f}_{L^2(\mu)}\le M\norm{f}_{G\psi(\mu)}$. Inserting this in \eqref{eq:sharp} and taking the supremum over $s>4$ proves the upper bound. The function $\zeta$ is admissible by the properties of $C$ above. For $f=1$, we have $\norm{1}_{G\psi}=1/m$ and $\norm{T1}_{G\zeta}=1/M$, proving the lower bound and the equality assertion.
\end{proof}
\begin{remark}
The norm equality is not claimed for arbitrary generating functions when $m<M$. As examples with $m=M$, take a constant generating function, or $\psi(p)=1+(p-2)^2$ on $(1,b)$ with $b>2$. For the latter, the pointwise sharp target function in the theorem is $\zeta(s)=C(s)$, and the constant input realizes equality simultaneously for every output exponent.
\end{remark}

\section{Distribution estimates and their sharp order near the maximum}
For $f\in L^2(\Sph,\mu)$, Cauchy--Schwarz gives $\norm{Tf}_{L^\infty(\R^3)}\le\norm{f}_{L^2(\mu)}$. This bound is sharp. For $0<t<1$ define
\[
 \mathcal D(t)=\sup_{\norm{f}_{L^2(\mu)}\le1}
 \bigl|\{x\in\R^3:|Tf(x)|\ge t\}\bigr|,
\]
where vertical bars on sets denote three-dimensional Lebesgue measure.
\begin{theorem}\label{thm:tail}
For $0<t<1$,
\begin{equation}\label{eq:tailopt}
 \mathcal D(t)\le\inf_{s\ge4} 4\pi I(s,2)t^{-s}.
\end{equation}
Moreover,
\begin{align}\label{eq:lowerlim}
 \liminf_{t\uparrow1}\frac{\mathcal D(t)}{(1-t)^{3/2}}
 &\ge\frac{4\pi}{3}\,6^{3/2},\\
 \label{eq:upperlim}
 \limsup_{t\uparrow1}\frac{\mathcal D(t)}{(1-t)^{3/2}}
 &\le (4\pi e)^{3/2}.
\end{align}
In particular, the power $3/2$ in this uniform upper bound cannot be improved.
\end{theorem}
\begin{proof}
Chebyshev's inequality and \eqref{eq:sharp} give \eqref{eq:tailopt}. Set $\delta=-\log t>0$ and take $s=3/(2\delta)$, which is at least four for all $t$ sufficiently close to one. By \eqref{eq:Casy},
\[
 4\pi I(s,2)t^{-s}
 =(1+o(1))(6\pi)^{3/2}\left(\frac{2\delta}{3}\right)^{3/2}e^{3/2}
 =(1+o(1))(4\pi e)^{3/2}\delta^{3/2}.
\]
Since $\delta\sim1-t$, this proves \eqref{eq:upperlim}.

For the lower bound choose $f=1$, which has $L^2(\mu)$ norm one. For any sufficiently small $r_0>0$, $\sup_{r\ge r_0}|\sinc r|<1$. On $(0,r_0)$ the function $\sinc r$ is positive and strictly decreasing, as follows from its derivative or its Taylor expansion. For $t$ sufficiently close to one, the set $\{|T1|\ge t\}$ is exactly a closed ball of radius $R(t)$, where $\sinc R(t)=t$ and $R(t)\to0$. The expansion $\sinc r=1-r^2/6+O(r^4)$ implies $R(t)\sim\sqrt{6(1-t)}$. The volume of this ball is asymptotic to $(4\pi/3)6^{3/2}(1-t)^{3/2}$. This proves \eqref{eq:lowerlim}.
\end{proof}
\begin{theorem}[Exact near-maximum asymptotics]\label{thm:exacttail}
For the same normalized sphere extension operator,
\begin{equation}\label{eq:exacttail}
 \mathcal D(t)\sim \frac{4\pi}{3}\,6^{3/2}(1-t)^{3/2},\qquad t\uparrow1.
\end{equation}
\end{theorem}
\begin{proof}
Let $f$ have $L^2(\mu)$ norm at most one and write $E_t=\{x:|Tf(x)|\ge t\}$. If $E_t$ is nonempty, then $f\ne0$; replacing $f$ by $f/\norm{f}_2$ can only enlarge this set. Thus we may assume $\norm{f}_2=1$.
For each $x\in\R^3$ let $v_x(\omega)=e^{ix\cdot\omega}$, a unit vector of $L^2(\mu)$. Use the inner product linear in its first argument. Then $Tf(x)=\langle f,v_x\rangle$ and
\[
 \abs{\langle v_x,v_y\rangle}=|\sinc(|x-y|)|.
\]
If $x,y\in E_t$, decompose $v_x=a_x f+w_x$ and $v_y=a_y f+w_y$ with $w_x,w_y\perp f$. We have $|a_x|,|a_y|\ge t$ and $\norm{w_x}_2,\norm{w_y}_2\le\sqrt{1-t^2}$. By the reverse triangle inequality and Cauchy--Schwarz,
\[
 |\sinc(|x-y|)|\ge |a_x a_y|-\norm{w_x}_2\norm{w_y}_2\ge2t^2-1.
\]
For $t$ sufficiently close to one, the set of radii $r\ge0$ with $|\sinc r|\ge2t^2-1$ is exactly $[0,R(2t^2-1)]$, with $R$ as in the proof of Theorem~\ref{thm:tail}. Hence the diameter of $E_t$ is at most $d_t=R(2t^2-1)$. The set $E_t$ is closed by continuity of $Tf$ (which follows from dominated convergence), and is bounded whenever it is nonempty. By the isodiametric inequality in $\R^3$,
\[
 |E_t|\le \frac{4\pi}{3}\left(\frac{d_t}{2}\right)^3.
\]
For completeness, this inequality follows from Brunn--Minkowski: $E_t-E_t$ is contained in the closed ball of radius $d_t$, and $|E_t-E_t|^{1/3}\ge2|E_t|^{1/3}$. The inequality is trivial if $E_t$ is empty or has measure zero.
Since $1-(2t^2-1)=2(1-t)(1+t)\sim4(1-t)$, the expansion of $R$ gives $d_t/2\sim\sqrt{6(1-t)}$. The resulting upper bound is independent of $f$. Combining it with \eqref{eq:lowerlim} gives \eqref{eq:exacttail}.
\end{proof}

\begin{corollary}
Under the assumptions of Theorem~\ref{thm:sphere}, let $B=M\norm{f}_{G\psi(\Sph,\mu)}>0$. Then $\norm{Tf}_{\infty}\le B$ and
\[
 |\{x:|Tf(x)|\ge u\}|\le\inf_{s\ge4}4\pi I(s,2)(B/u)^s,\qquad u>0.
\]
For $0<u<B$ with $u/B\uparrow1$, the right-hand side is bounded above by $((4\pi e)^{3/2}+o(1))(1-u/B)^{3/2}$. More precisely, Theorem~\ref{thm:exacttail} gives the uniform upper bound $((4\pi/3)6^{3/2}+o(1))(1-u/B)^{3/2}$ for the superlevel-set volume. If $m=M$, this leading constant and the power $3/2$ are sharp uniformly over the inputs normalized by $B=1$.
\end{corollary}
\begin{proof}
Theorem~\ref{thm:sphere} gives $\norm{f/B}_{L^2(\mu)}\le1$. Apply Theorems~\ref{thm:tail} and~\ref{thm:exacttail} to $f/B$, and for sharpness when $m=M$ use $f=1$, for which $B=1$.
\end{proof}

\section{Concluding remarks}
The extrapolation principle organizes admissible ordinary Lebesgue bounds into a single Grand Lebesgue space bound. In the sphere example, an exact ordinary extension constant leads to an exact GLS operator norm under a condition on the generating function. The weighted sinc integral gives explicit estimates at the boundaries of its convergence region and at large output exponents. The latter asymptotic yields a moment-based distribution estimate with sharp order near the maximal possible modulus. A separate geometric argument based on the diameter of superlevel sets determines the exact leading constant in this regime, without requiring the sharp ordinary extension inequality for that asymptotic result. Analogous applications to other geometrical operators require suitable ordinary Lebesgue estimates and, for sharpness, a separate analysis of extremizing functions.

\paragraph{Acknowledgements.} M.R. Formica is a member of Gruppo Nazionale per l'Analisi Matematica, la Probabilit\`a e le loro Applicazioni (GNAMPA) of the Istituto Nazionale di Alta Matematica (INdAM) and a member of the UMI group ``Teoria dell'Approssimazione e Applicazioni (T.A.A.)'' and is partially supported by the INdAM-GNAMPA project, Risultati di regolarit\`a per PDEs in spazi di funzione non-standard, codice CUP E53C22001930001.


\begin{thebibliography}{9}
\bibitem{Fiorenza} A. Fiorenza and G.E. Karadzhov, Grand and small Lebesgue spaces and their analogs, \emph{Z. Anal. Anwend.} \textbf{23} (2004), 657--681.
\bibitem{FOS} M.R. Formica, E. Ostrovsky and L. Sirota, Grand quasi Lebesgue spaces, \emph{J. Math. Anal. Appl.} \textbf{504} (2021), 125369.
\bibitem{Tail} M.R. Formica, E. Ostrovsky and L. Sirota, Tail estimates in Grand Lebesgue Spaces with applications to Riesz transforms, \emph{Ricerche di Matematica} (2026), \href{https://doi.org/10.1007/s11587-026-01169-7}{doi:10.1007/s11587-026-01169-7}.
\bibitem{Foschi} D. Foschi, Global maximizers for the sphere adjoint Fourier restriction inequality, \emph{J. Funct. Anal.} \textbf{268} (2015), 690--702, \href{https://doi.org/10.1016/j.jfa.2014.10.015}{doi:10.1016/j.jfa.2014.10.015}.
\bibitem{LOS} E. Liflyand, E. Ostrovsky and L. Sirota, Structural properties of bilateral Grand Lebesgue spaces, \emph{Turkish J. Math.} \textbf{34} (2010), 207--219.
\bibitem{OSR} E. Ostrovsky, L. Sirota and E. Rogover, Integral operators in bilateral grand Lebesgue spaces, \href{https://arxiv.org/abs/0912.2538}{arXiv:0912.2538} (2009).
\bibitem{Tang} H. Tang and Z. Xu, Sharp Fourier extension inequalities on $\mathbb S^2$ for all $q>4$, preprint, \href{https://arxiv.org/abs/2611.20898}{arXiv:2611.20898} (2026).
\end{thebibliography}
\end{document}